\documentclass[11pt,a4paper]{amsart}

\usepackage[T1]{fontenc}
\usepackage[utf8]{inputenc}
\usepackage{lmodern}
\usepackage[margin=31mm]{geometry}
\usepackage{microtype}
\usepackage{needspace}
\usepackage{tikz-cd}
\usepackage{amsmath,amssymb,mathtools,mathrsfs}
\usepackage{hyperref}
\newtheorem{theorem}{Theorem}[section]

\theoremstyle{definition}

\theoremstyle{remark}

\title{The Strength of Killing CH by Adding a Real}

\author[M.\  Golshani]{Mohammad Golshani}

\address{Mohammad Golshani, School of Mathematics, Institute for Research in Fundamental Sciences (IPM), P.O.\ Box:
19395--5746, Tehran, Iran.}

\email{golshani.m@gmail.com}

\author[R.\  Schindler]{Ralf Schindler}

\address{Ralf Schindler, Institut f\"{u}r Mathematische Logik, Universit\"{a}t M\"{u}nster, Einsteinstr. 62, FRG.}

\email{rds@uni-muenster.de}

\author[Sh.\  Sorouri]{Shervin Sorouri}

\address{Shervin Sorouri, Institut f\"{u}r Mathematische Logik, Universit\"{a}t M\"{u}nster, Einsteinstr. 62, FRG.}

\email{ssorour2@uni-muenster.de}

\thanks{The first author's research has been supported by a grant from IPM (No. 1405030417). The second and third authors were funded by the Deutsche Forschungsgemeinschaft (DFG, German Research Foundation) under Germany's Excellence Strategy EXC 2044/2 –390685587, Mathematics Münster: Dynamics–Geometry–Structure.}

\begin{document}
\begin{abstract}
Assume $W=\mathbf{L}[A]\subseteq V=\mathbf{L}[A,x]$ have the same
cardinals, where $x$ is a real and $W\models\mathrm{GCH}$.
Assuming that $0^{\mathrm{long}}$ does not exist, we show that if
$2^{\aleph_0}\geq\lambda\geq\aleph_2$ in $V$, then the common core
model has at least $\lambda$ measurable cardinals, except possibly
when $\lambda=\eta^+$ and $\operatorname{cf}^V(\eta)=\omega$,
in which case it has at least $\eta$ measurable cardinals.
\end{abstract}
\maketitle

\section{Introduction}
In \cite[Theorem 4]{ShelahWoodin}, S.\ Shelah and W.H.\ Woodin constructed a pair of inner models with the following properties. 
$W$ is an inner model of $V$, $W=\mathbf{L}[A]\subseteq \mathbf{L}[A,x]=V$, where $A\subseteq\mathrm{OR}$ and $x\in\mathbb R$,
$W\models\mathrm{GCH}$, $W$ and $V$ have the same
cardinals, and in $V$,
$2^{\aleph_0}\geq\lambda$ for some cardinal $\lambda\geq\aleph_2.$ In order to achieve this, they need an inner model $L[E]$ of $W$ with $\lambda$ many measurable cardinals, unless $\lambda = \eta^+$ for some cardinal $\eta$ of countable cofinality in $V$ in which case they only need $\eta$ many measurable cardinals in $L[E]$. 

In \cite[Chap.\ XIII \S 4]{Shelah}, S.\ Shelah shows, using the Strong Covering Theorem for the Dodd-Jensen core model, that {\em one} measurable cardinal is necessary in order to be able to construct one such pair of models. 

The obvious question which had been open since the mid-1980s was: How many measurable cardinals does one need in order to construct such a pair, i.e., to kill $\mathrm{CH}$ by adding a real in this fashion? Cf.\ \cite{SchindlerSteel}.
We answer this question by showing the following.

\begin{theorem}\label{main-thm}
	Let $W$ be an inner model of $V$, $W=\mathbf{L}[A]\subseteq \mathbf{L}[A,x]=V$, where $A\subseteq\mathrm{OR}$ and $x\in\mathbb R$,
	$W\models\mathrm{GCH}$, $W$ and $V$ have the same
	cardinals, and in $V$,
	$2^{\aleph_0}\geq\lambda$ for some cardinal $\lambda\geq\aleph_2.$ There is then an inner model $L[E]$ of $W$ with $\lambda$ many measurable cardinals, unless $\lambda = \eta^+$ for some cardinal $\eta$ of countable cofinality in $V$ in which case $L[E]$ has at least $\eta$ many measurable cardinals. 
\end{theorem}

\section{Preliminaries}

Our proof will make use of Koepke's core model below $0^{\mathrm{long}}$, which was built in Koepke's Ph.D.\ Thesis \cite{Koepke}. A premouse $M$ is {\em short} iff the order type of the set of measurable cardinals of $M$ is smaller than the least measurable cardinal of $M$ (cf.\ \cite[Definition 5.15]{Koepke}). Under the hypothesis that every mouse is short, abbreviated by ``$0^{\mathrm{long}}$ does not exist,'' \cite{Koepke} constructs the core model, which we will denote by $K$. Our proof will need a couple of properties of $K$ which we are going to state now.

We did not find a reference for the first property that we shall need, so we give a proof.

\begin{theorem}\label{same-K} Assume that $0^{\mathrm{long}}$ does not exist. Let $W \subseteq V$ be an inner model of $V$ such that every cardinal of $W$ is also a cardinal of $V$.
Then $W$ and $V$ have the same core model.
\end{theorem}
\begin{proof}
(Sketch) Let us write $K^W$ for the core model of $W$ and $K$ for the core model of $V$.
If $\kappa$ is a singular cardinal of $W$, then $\kappa^{+K^W} = \kappa^{+W} = \kappa^{+V}$ by Weak Covering inside $W$ (see \cite[Theorem 19.6 (ii)]{Koepke}) and by our hypothesis. This readily implies that $K^W$ is universal which in turn gives that $K^W$ is an iterate of $K$. (See e.g.\ \cite[Theorem 4.12]{mitchell}.) Let $i \colon K \rightarrow K^W$ denote the iteration map.

We aim to show that $i$ is the identity, so let us assume that this is not true, and write $\kappa_0={\mathrm crit}(i)$.

By $\lnot 0^{\mathrm{long}}$, the iteration from $K$ to $K^W$ has set length, say it has length $\alpha$. Let $S$ denote the class of cardinals whose cofinality is a successor cardinal $\geq \alpha^+$. The definition of $S$ is absolute between $W$ and $V$, and if $\kappa \in S$, then $i(\kappa)=\kappa$.
Let $$k \colon {\bar K} \cong {\mathrm{Hull}}^{K^W}(\kappa_0 \cup S) \prec K^W.$$ 
As this hull is contained in the range
of $i$, we get the following commuting diagram.
\[
\begin{tikzcd}[row sep=large, column sep=5em]
	K \arrow[r,"i"] & K^W \\
	& \operatorname{Hull}^{K^W}(\kappa_0 \cup S)
	\arrow[u,hook] \\
	& \overline K \arrow[u,"\cong","k"'] \arrow[uul,"j"]
\end{tikzcd}
\]
Let $\lambda \in S$ be a singular limit cardinal with $\mathrm{Card}(S \cap \lambda)=\lambda$ (e.g., $\lambda$ is a fixed point of the $\aleph$-function). We have that $i(\lambda)=k(\lambda)=j(\lambda)$. Let us also assume that $\lambda$ is bigger than all the measurable cardinals of $K^W$, so that by Jensen Covering, $\lambda$
is a singular cardinal in $K^W$ (see \cite[Theorem 19.6 (ii)]{Koepke}) and hence in $\overline K$.

We claim that ${\mathcal P}(\kappa_0) \cap K \subset {\overline K}$.
Otherwise the comparison of $K$ with $\overline K$ will drop
on the $K$-side, and the $\overline K$-side is simple.
The comparison must then last $\infty+1$ steps, and we may have picked $\lambda$ in a way that on the
$\overline K$-side there will be only padding from some point
$<\lambda$ onward and $\lambda$ is a fixed point of the iteration map from $\overline K$ into the final iterate on the $\overline K$-side.

Let $\mathcal M_\infty,\mathcal N_\infty$ denote the final iterates
from the $K^V,\overline K$-side respectively. We will have
\[
\begin{aligned}
	\mathcal M_\infty&\models\text{$\lambda$ is inaccessible},\\
	\mathcal N_\infty&\models\text{$\lambda$ is singular}, and \\
	\mathcal M_\infty&\triangleright\mathcal N_\infty. 
\end{aligned}
\]
This is a contradiction.
Hence ${\mathcal P}(\kappa_0) \subset {\overline K}$. 

As ${\mathrm{Hull}}^{K^W}(\kappa_0 \cup S) \subseteq {\mathrm ran}(i)$, ${\mathrm crit}(k) = \kappa_0$. Moreover, by $\lnot 0^{\mathrm{long}}$, $\kappa_0$ is the $\beta^{\mathrm th}$ measurable cardinal of $K$ for some $\beta<\kappa_0$, so that $i(\kappa_0) \in {\mathrm{Hull}}^{K^W}(\kappa_0 \cup S)$ is the $\beta^{\mathrm th}$ measurable cardinal of $K^W$. This means that $i(\kappa_0) = k(\kappa_0)$, so that by $i = k \circ j^{-1}$, $j \upharpoonright \kappa_0+1 = id$.

Now let $X \in {\mathcal P}(\kappa_0) \cap K$. Then $\kappa_0 \in i(X)$ iff $\kappa_0 \in k \circ j^{-1}(X) = k(X)$. But $k$ can be computed inside $W$, so that the first measure used in iteration from $K$ to $K^W$ is an element of $W$, and is hence on the $K^W$-sequence. (Cf.\ \cite[Definition 4.1, 2.(b)]{mitchell} and the comments in the second next paragraph after that definition.) Contradiction!
\end{proof}

The other property of $K$ which we are going to exploit is strong covering. In order to state it, let us introduce the following notation. If $0^{\mathrm{long}}$ does not exist, then $K$ has only set many measurable cardinals. Let $\eta(K)$ denote the order type of the measurable cardinals of $K$. For $i< \eta(K)$, let $\kappa_i^K$ denote the $i^{\mathrm{th}}$ measurable cardinal of $K$ and let ${\bar \kappa}_i^K = \sup_{j<i} \, \kappa_j^K < \kappa_i^K$. Also, let $\gamma(K) = \sup_{i<\eta(K)} \, \kappa_i^K$.

\begin{theorem}\label{covering} {\em (Koepke)}
	Assume that $0^{\mathrm{long}}$ does not exist. Let $\theta$ be an uncountable cardinal and let $Z \subseteq H_\theta$. There is then an elementary substructure $$X \prec H_\theta$$ and there are $\rho \in \mathrm{OR}$, a function $h$ in $K$, and some set $C \subset \bigcup_{i<\eta(K)} \, ({\bar \kappa}_i^K,\kappa_i^K)$ with the following properties.
	\begin{enumerate}
		\item[(a)] $Z \subseteq X$,
		\item[(b)] $\mathrm{Card}(\rho) \leq \mathrm{Card}(Z) + \aleph_1$,
		\item[(c)] for each $i<\eta(K)$, $\mathrm{otp}(C \cap ({\bar \kappa}_i^K,\kappa_i^K)) \leq \omega$, and
		\item[(d)] $X \cap \theta = h \mbox{'' } ([\rho \cup C]^{<\omega})$.
	\end{enumerate}
\end{theorem}

The proof of Theorem \ref{covering} is produced by the proof of \cite[Theorem 3.23]{Koepke2}. The statement of \cite[Theorem 3.23]{Koepke2} is stronger in that it says that a Prikry system for $K$ may actually be chosen beforehand in a way that a subsystem of this one uniform  Prikry system may always work as the $C$ in Theorem \ref{covering} above. \cite[Theorem 3.23]{Koepke2} is weaker (at least on the face of it) as in contrast to Theorem \ref{covering} it only produces a covering set. ``Strong covering'' refers to the fact that the covering set is also the trace of a substructure of an initial segment of $V$. As a matter of fact, the proof of \cite[Theorem 3.23]{Koepke2} routinely produces this additional feature, strong covering.

Strong covering for $L$ is shown in \cite[Chap.\ 11.2]{book}. The reader may want to check out \cite{mitchell} for a proof of Theorem \ref{covering}.

\section{The main result}

We are now ready to give a proof of our main result, Theorem \ref{main-thm}.

\begin{proof}
We may assume that $0^{\mathrm{long}}$ does not exist, as otherwise the conclusion is trivial. We will write $K$ for the common core model of $W$ and $V$. (Cf.\ Theorem \ref{same-K}.) We are going to verify that $L[E]=K$ will witness the conclusion of the theorem.	
	
We will prove this by induction on $\lambda$.
If $\lambda$ is a limit, the induction step is trivial,
and if $\operatorname{cf}(\lambda)=\omega$ in $V$, then automatically
$2^{\aleph_0}\geq\lambda^+$ in $V$.

So let us assume $\lambda=\eta^+$
and $\operatorname{cf}(\eta)>\omega$ in $V$ (and hence in $W$).
If $\eta$ is regular in $V$, then we will actually not
make use of our inductive hypothesis that there are
$\geq\eta$ measurables in $K$.

We assume that $\mathbf{L}[A,x]$ has $\geq\lambda$
many reals. Let $\theta$ be a sufficiently big cardinal. By Theorem \ref{covering} we may choose
\[
Y\prec \mathbf{L}_\theta[A,x]
\]
of size $\lambda$ such that $Y$ contains $\lambda$ many
reals and there are $\rho \in {\mathrm{OR}}$, a function $h \in K$, and a set $C \subset \bigcup_{i<\eta(K)} \, ({\bar \kappa}_i^K,\kappa_i^K)$ such that
	\begin{enumerate}
	\item[(a)] $\mathrm{Card}(\rho) = \lambda$,
	\item[(b)] for each $i<\eta(K)$, $\mathrm{otp}(C \cap ({\bar \kappa}_i^K,\kappa_i^K)) \leq \omega$, and
	\item[(c)] $Y \cap \theta = h \mbox{'' } ([\rho \cup C]^{<\omega})$.
\end{enumerate}
Making use of some bijections $\theta \leftrightarrow \mathbf{L}_\theta[A]$ and $\lambda \leftrightarrow \rho$, both in $W$, there is then also some function $f \in W$ such that 
\begin{enumerate}
	\item[(d)] $Y \cap \mathbf{L}_\theta[A] = f \mbox{'' } ([\lambda \cup C]^{<\omega})$.
\end{enumerate}

For $a,b\in[C]^{<\omega}$, $a\subset b$, let us write $Y_a=f \mbox{'' } ([\lambda\cup a]^{<\omega})$, let $\overline{Y}_a$ be
the transitive collapse of $Y_a$, and let
$\pi_{ab}:\overline{Y}_a\longrightarrow\overline{Y}_b$
be induced by the collapsing maps.
Individually, $\overline{Y}_a,\pi_{ab}\in \mathbf{L}_{\lambda^+}[A]$.\footnote{We may assume $\mathbf{L}_\alpha[A]=H_\alpha^{\mathbf{L}[A]}$ for all infinite $\alpha$.}

Suppose there are at most $\eta$
measurables in $K$, so that
$\overline{\overline{C}}\leq\eta$.
Modulo a bijection
$\lambda^+\leftrightarrow \mathbf{L}_{\lambda^+}[A]$
in $\mathbf{L}[A]$, the directed system
\[
\bigl(\overline{Y}_a,\pi_{ab}:a\subset b\in[C]^{<\omega}\bigr)
\]
is then coded by some element $X$ of
$[\lambda^+]^\eta\cap Y$.

Let $f_0:\lambda\leftrightarrow\sup(X)$, and
$f_1:\eta\leftrightarrow\sup(f_0^{-1}{}''X)$,
where $f_0,f_1\in \mathbf{L}[A]$. Let
\[
Z=f_1^{-1}\circ f_0^{-1}{} \mbox{'' } X\oplus x
  \in\mathcal P(\eta)\cap V.
\]
It is now easy to see that every real in $Y$ is also in
$\mathbf{L}_{\lambda^+}[A,Z]$.

\medskip
\noindent\textit{Case 1.}\quad
$\eta$ is regular in $V$.

Let $y\in\mathbb R\cap \mathbf{L}_{\lambda^+}[A,Z]$,
say $y\in \mathbf{L}_\alpha[A,Z]$, $\alpha<\lambda^+$.
Let $g_0:\lambda\leftrightarrow\alpha$ in $\mathbf{L}[A]$.
There is a club $D\subseteq\lambda$ such that for all
$\xi\in D$, $g_0 \mbox{'' } \xi=X_\xi\cap\alpha$ for some
$X_\xi \prec \mathbf{L}_\alpha[A,Z]$ with $y\in X_\xi$.
Let $\xi_0$ be such a $\xi$, and let
\[
\mathbf{L}_\beta[\overline A,Z]\cong X_{\xi_0}\prec \mathbf{L}_\alpha[A,Z].
\]
Then $\overline A\in \mathbf{L}[A]$ and $\beta<\lambda$.

Let $g_1:\eta\leftrightarrow\beta$ in $\mathbf{L}[A]$.
There is a club $E\subseteq\eta$ such that for all
$\zeta\in E$, $g_1 \mbox{'' } \zeta=X^\zeta\cap\beta$ for some
$X^\zeta\prec \mathbf{L}_\beta[\overline A,Z]$ with $y\in X^\zeta$ and
$\overline\eta=X\cap\eta\in\eta$.
Let $\zeta_1$ be such a $\zeta$, and let
\[
y\in \mathbf{L}_\gamma[A',Z\cap\overline\eta]
\cong X^\zeta\prec \mathbf{L}_\beta[\overline A,Z].
\]
Then $A'\in \mathbf{L}[A]$ and $\gamma<\eta$.

We have shown that the $\lambda$ many reals from
$\mathbf{L}_{\lambda^+}[A,Z]$ are all in $\mathbf{L}_\eta[A,Z]$.
This is a contradiction.

\medskip
\noindent\textit{Case 2.}\quad
$\eta$ is singular in $V$.

Notice that by covering, if $\eta$ is regular
in $W$, then $\eta$ is measurable in $K$ and
$\operatorname{cf}(\eta)=\omega$.
But we assume $\operatorname{cf}(\eta)>\omega$.
Hence $\eta$ is also singular in $W$ and
$\operatorname{cf}(\eta)>\omega$ in $W$. (See e.g.\ \cite{cox}.)

We now use our induction hypothesis and
$\neg 0^{\mathrm{long}}$.
We know that there are $\geq\eta$ measurables
in $K$, so that the least measurable
cardinal of $K$ must be $>\eta$
and hence $>\lambda=\eta^+=\eta^{+K}$.

Again, let $y\in\mathbb R\cap \mathbf{L}_{\lambda^+}[A,Z]$.
Arguing exactly as before, $y\in \mathbf{L}_\beta[\overline A,Z]$,
where $\overline A\in \mathbf{L}[A]$, $\beta<\lambda$.
Now as the least measurable cardinal of $K$ is
$>\lambda>\beta$, $C\cap\beta$ is at most finite,
so that we may pick some
\[
X'\prec \mathbf{L}_\beta[\overline A,Z]
\]
of size $\aleph_0$ such that $y\in X'$ and
$X'\cap\beta\in \mathbf{L}[A]$.
Then if
\[
\mathbf{L}_\gamma[A',Z']\cong X'\prec \mathbf{L}_\beta[\overline A,Z],
\]
$A'\in \mathbf{L}[A]$, $\gamma<\omega_1$, and $Z'$ is
$Z\cap(X\cap\eta),$
where $X \cap \eta \in [\eta]^{\aleph_0}\cap W.$
As $\operatorname{cf}(\eta)>\omega$ in $W$, there are
$\leq\eta$ such $X\cap\eta$.
That means that there are at most $\eta$ many
$\mathbf{L}_\gamma[A',Z']$ as above, and as each of them
is countable, there are hence only $\eta$ many
reals $y$ as above. This is again a contradiction.
\end{proof}

{\bf AI Declaration.} The result was first obtained using ChatGPT-6 Astra. The current proof is due to the authors.


\begin{thebibliography}{9}
\bibitem{cox}
S.\ Cox, \emph{Covering theorems for the core model, with applications}, Ph.D.\ Thesis, UC Irvine, 2009.

\bibitem{Koepke}
P.\ Koepke, \emph{A theory of short core models and some applications}, Dissertation zur Erlangung des Doktorgrades der Mathematischen Fakult\"at der Albert-Ludwigs-Universit\"at, Freiburg i.\ Br.\ 1983.

\bibitem{Koepke2}
P.\ Koepke, \emph{Some applications of short core models}, Ann.\ Pure Appl.\ Logic {\bf 37} (1988), pp.\ 179-204.

\bibitem{mitchell}
W.\ Mitchell, \emph{The Covering Lemma}, in: Handbook of Set Theory (Foreman, Kanamori, eds.), Vol.\ 3, pp.\ 1497-1594, Springer-Verlag 2010.

\bibitem{SchindlerSteel}
R.\ Schindler and J. R. Steel (eds.),
\emph{List of open problems in inner model theory},
Problem~6, \url{https://ivv5hpp.uni-muenster.de/u/rds/list.html}.

\bibitem{book}
R.\ Schindler, \emph{Set theory. Exploring independence and truth}, Springer-Verlag 2014.

\bibitem{Shelah}
S.\ Shelah, \emph{Proper Forcing}, Springer-Verlag 1982.

\bibitem{ShelahWoodin}
S.\ Shelah and W.H.\ Woodin,
\emph{Forcing the failure of CH by adding a real},
J.\ Symbolic Logic \textbf{49} (1984), no.~4, 1185--1189.


\end{thebibliography}
\end{document}